\documentclass[pdflatex,sn-mathphys,Numbered]{sn-jnl}

\usepackage{graphicx}
\usepackage{amsmath,amssymb,amsfonts}
\usepackage{amsthm}
\usepackage{mathrsfs}
\usepackage{xcolor}
\usepackage{textcomp}
\usepackage{manyfoot}
\usepackage{enumerate}
\let\orcidlogo\relax
\usepackage{orcidlink}

\theoremstyle{plain}
\newtheorem{theorem}{Theorem}[section]
\newtheorem{proposition}[theorem]{Proposition}
\newtheorem{lemma}[theorem]{Lemma}
\newtheorem{coro}[theorem]{Corollary}
\newtheorem*{theoremA}{Theorem A}
\theoremstyle{remark}
\newtheorem{remark}[theorem]{Remark}

\numberwithin{equation}{section}

\newcommand{\Z}{\mathbb{Z}}
\newcommand{\Q}{\mathbb{Q}}
\newcommand{\C}{\mathbb{C}}
\newcommand{\Qbar}{\overline{\mathbb{Q}}}

\begin{document}

\title[Reciprocal sums of powers of binary recurrences]{Transcendence of reciprocal sums of powers of binary recurrence sequences}

\author[1]{\fnm{A.} \sur{Mukhopadhyay}{ \orcidlink{0009-0002-2256-6366}}}\email{arunabha.1966@gmail.com}

\author[2]{\fnm{S. S.} \sur{Rout}}\email{sudhansu@nitc.ac.in}

\author*[3]{\fnm{K.} \sur{Srinivas}}\email{ksrinivas@labs.iisertirupati.ac.in}

\affil[1]{\orgname{The Institute of Mathematical Sciences}, \orgaddress{\street{IV Cross Road, CIT Campus, Taramani}, \city{Chennai}, \postcode{600113}, \state{Tamil Nadu}, \country{India}}}

\affil[2]{\orgdiv{Department of Mathematics}, \orgname{National Institute of Technology Calicut}, \orgaddress{\city{Kozhikode}, \postcode{673601}, \state{Kerala}, \country{India}}}

\affil*[3]{\orgdiv{Department of Mathematics}, \orgname{Indian Institute of Science Education and Research (IISER) Tirupati}, \orgaddress{\city{Tirupati}, \postcode{517619}, \state{Andhra Pradesh}, \country{India}}}

\abstract{\unboldmath We study the arithmetic nature of lacunary sums of reciprocal powers of the form $\sum_{k\ge0} a_k/(R_{d^k}+b)^m$, where $(R_n)$ is a binary recurrence sequence of integers. Using Mahler's method, we prove that these numbers are transcendental in almost all cases, and we determine the cases in which they are algebraic. The key ingredient in our proof is a necessary and sufficient condition for the rationality of the associated Mahler function. As a consequence we obtain identities such as $\sum_{k\ge1}4^k/L_{2^k}^2=4/5$ for the Lucas numbers.}



\maketitle

\section{Introduction}\label{sec:intro}

Let $(R_n)_{n\ge0}=R_n(A,B,R_0,R_1)$ be a binary recurrence sequence of integers, that is,
\begin{equation}\label{eq1}
R_n=AR_{n-1}+BR_{n-2}\qquad(n\ge2),
\end{equation}
where $A,B\in\Z$ with $B\neq0$ and $R_0,R_1$ are integers, not both zero. Let $\alpha,\beta$ be the roots of the companion polynomial $x^2-Ax-B$ and let $D=A^2+4B$ be its discriminant, so that $\alpha+\beta=A$ and $\alpha\beta=-B$. If $\alpha\neq\beta$, then
\begin{equation}\label{eq2}
R_n=g_1\alpha^n+g_2\beta^n,
\end{equation}
 where $g_1={(R_1-R_0\beta)}/{(\alpha-\beta)}$ and $g_2=(\alpha R_0-R_1)/(\alpha-\beta)$. We say that $(R_n)$ is \emph{non-degenerate} if $g_1g_2\alpha\beta\neq0$ and $\alpha/\beta$ is not a root of unity.
 Throughout the paper we assume that $D>0$, and we label the roots so that $|\alpha|\ge|\beta|$. It is easy to see that in the non-degenerate case $|\alpha|>|\beta|$ and $A\neq0$; moreover $|\alpha|^2>|\alpha\beta|=|B|\ge1$, so that $|\alpha|>1$. The Fibonacci numbers $F_n$ and the Lucas numbers $L_n$ are the sequences with $(A,B)=(1,1)$ and initial values $F_0=0,\ F_1=1$ and $L_0=2,\ L_1=1$ respectively.
 
\medskip
\medskip
The study of the arithmetic nature of reciprocal sums of such sequences has a long history. In 1878 E.~Lucas \cite{lucas1878} showed that
\[
\sum_{k\ge0}\frac{1}{F_{2^k}}=\frac{7-\sqrt5}{2}.
\]
The full series $\zeta_F(s)=\sum_{n\ge1}F_n^{-s}$  called Fibonacci zeta function, has also attracted a lot of attention. In 1989 R.~Andr\'e-Jeannin \cite{Jeannin1989} proved that $\zeta_F(1)$ is irrational, and in 1997 D.~Duverney, Ke.~Nishioka, Ku.~Nishioka and I.~Shiokawa \cite{Duverney1997} proved, using Nesterenko's theorem on the Ramanujan functions, that $\zeta_F(2m)$ is transcendental for every integer $m\ge1$. C.~Elsner, S.~Shimomura and I.~Shiokawa \cite{Elsner2007, Elsner2008} proved algebraic independence results for these values and for related sums over odd indices. The analytic continuation of $\zeta_F$ was obtained by L.~Navas \cite{Navas2001}, M.~Ram Murty \cite{RamMurty2013} reinterpreted the transcendence of $\zeta_F(2m)$ through modular forms, and K.~Kamano \cite{Kamano2013} extended the analytic theory to Lucas zeta functions. These transcendence results rely on the modular structure available for the Fibonacci and Lucas numbers (and, more generally, for recurrences with $B=\pm1$), and they do not seem to extend to general binary recurrences.

\medskip
A second line of research, based on Mahler's method, concerns \emph{lacunary} sums, that is, sums along a geometric progression of indices. Here and in what follows, $\sum'$ indicates that the terms with vanishing denominator are omitted. In 1987 P.~Bundschuh and A.~Peth\H{o} \cite{bp1987} proved that $\sum_{k\ge0}c_k/F_{2^k}$ is transcendental for every non-constant periodic sequence $(c_k)$ of algebraic numbers, and that $\sum_{k\ge0}c_k/L_{2^k}$ is transcendental for every periodic sequence $(c_k)$ which is not identically zero. P.-G.~Becker and T.~T\"opfer \cite{bt1994} proved, among other things, that $\sum_{k\ge0}1/F_{2^k+1}$ is transcendental, and that for a linear recurrence $R_n=b_1\rho_1^n+\cdots+b_r\rho_r^n$ with multiplicatively independent roots the sums $\sum'_{k\ge0}c_k/R_{ad^k}$ $(a\ge1)$ are transcendental. Building on the transcendence criteria of K.~Mahler and Ku.~Nishioka \cite{nishiokaLNM}, D.~Duverney, T.~Kanoko and T.~Tanaka \cite{dkt2002}, and T.~Kanoko, T.~Kurosawa and I.~Shiokawa \cite{kks2009}, determined the arithmetic nature of
\begin{equation}\label{eq:m1}
\sum_{k\ge0,\ R_{d^k}+b\neq0}\frac{a_k}{R_{d^k}+b}\qquad(d\ge2)
\end{equation}
for linear recurrences $(a_k)$ and integers $b$, in the cases where $D$ is not, respectively is, a perfect square. They showed that \eqref{eq:m1} is transcendental apart from a short list of exceptions, of which Lucas' identity is the prototype. T.~Kurosawa \cite{kurosawa2007, kurosawa2015} extended these results to more general series, and Ku.~Nishioka \cite{nishioka1997} proved algebraic independence results for sums of the type \eqref{eq:m1}.

\medskip
Much less is known for reciprocal sums of \emph{powers}. The following result is due to Ku.~Nishioka, T.~Tanaka and T.~Toshimitsu (see also \cite[p.~206]{tanaka1999}).

\medskip
\begin{theoremA}[Ku.~Nishioka, T.~Tanaka and T.~Toshimitsu \cite{nishioka1999}]
Let $a\ge1$ be an integer and let $(c_k)_{k\ge0}$ be a periodic sequence of algebraic numbers, not identically zero. Then the numbers
\[
\sum_{k\ge0}{}^{'}\frac{c_k}{(L_{ad^k+h})^m}\qquad(d\ge2,\ h\in\Z,\ m\ge1)
\]
are algebraically independent. The same holds with $F$ in place of $L$ if $(c_k)$ is not constant; if $(c_k)$ is constant, the same holds after excluding the algebraic number $\sum'_{k\ge0}c_k/F_{a2^k}$.
\end{theoremA}

\medskip
In 1999 T.~Tanaka \cite{tanaka1999} proved the algebraic independence of the numbers $\sum'_{k\ge0}k^l\alpha^k/(R_{a_k})^m$ for linear recurrences $(R_n)$ and index sequences $(a_k)$ which satisfy a linear recurrence but are \emph{not} geometric progressions. As noted in \cite[Remark 2]{tanaka1999}, the corresponding problem for geometric progressions of indices, without assuming that the roots of $(R_n)$ are multiplicatively independent, remained open.

\medskip
Thus, for the Fibonacci and Lucas numbers, with periodic coefficients and without a shift, the question is settled by Theorem A. One may ask what happens for a general binary recurrence, for coefficients given by an arbitrary linear recurrence, and in the presence of a shift $b$. In this paper, we consider the sums
\begin{equation}\label{eq6}
\Theta_m:=\sum_{k\ge0,\ R_{d^k}+b\neq0}\frac{a_k}{(R_{d^k}+b)^m},
\end{equation}
where $d\ge2$ and $m\ge1$ are integers, $b$ is an algebraic number and $(a_k)_{k\ge0}$ is a linear recurrence of algebraic numbers which is not identically zero. One may regard $\Theta_m$ as the value at $s=m$ of the lacunary Dirichlet series $\sum_ka_k(R_{d^k}+b)^{-s}$, a lacunary analogue of $\zeta_F(m)$.

\medskip
By Mahler's method, the transcendence of $\Theta_m$ reduces to deciding whether certain Mahler functions are rational. For $m=1$ the relevant functions are $\sum_ka^kz^{d^k}/(1+bz^{d^k}+cz^{2d^k})$, and their rational cases account for the exceptions in \cite{dkt2002, kks2009}. For $m\ge2$ one has to understand the functions
\begin{equation}\label{eq7}
f(z)=\sum_{k\ge0}a^k\left(\frac{z^{d^k}}{1+bz^{d^k}+cz^{2d^k}}\right)^m\qquad(a,b,c\in\C,\ a\neq0).
\end{equation}

The aim of this paper is to prove the following theorems. Our main result settles the case $m=2$ whenever $\alpha$ and $\beta$ are multiplicatively independent or $D$ is not a perfect square.

\medskip
\begin{theorem}\label{thm3}
Let $(R_n)_{n\ge0}$ be a non-degenerate binary recurrence sequence satisfying \eqref{eq1}, with $D>0$. Assume that $\alpha,\beta$ are multiplicatively independent or that $D$ is not a perfect square. Let $(a_k)_{k\ge0}$ be a linear recurrence of algebraic numbers which is not identically zero, let $b$ be an algebraic number and let $d\ge2$ be an integer. Then the number
\begin{equation}\label{eq9}
\Theta_2=\sum_{k\ge0,\ R_{d^k}+b\neq0}\frac{a_k}{(R_{d^k}+b)^2}
\end{equation}
is transcendental, except in the following case:
\begin{equation}\label{eq:E}
|B|=1,\quad d=2,\quad b=0,\quad 2R_1=AR_0,\quad a_k=\lambda4^k\ (k\ge0)\ \text{for some }\lambda\in\Qbar^{\times}.
\end{equation}
In case \eqref{eq:E}, the number $\Theta_2$ is algebraic.
\end{theorem}

\medskip
Note that the condition $2R_1=AR_0$ means $g_1=g_2$, that is, $R_n=\tfrac{R_0}{2}(\alpha^n+\beta^n)$ is a multiple of the companion Lucas sequence $V_n=\alpha^n+\beta^n$. In the exceptional case the sum can be evaluated explicitly. Therefore we have the following corollary.

\medskip
\begin{coro}\label{cor:exc}
Let $(R_n)$ be non-degenerate with $D>0$, $2R_1=AR_0$ and $|B|=1$. Then
\[
\sum_{k\ge0}\frac{4^k}{R_{2^k}^2}=\frac{4}{R_0^2D}\quad\text{if } B=-1,\qquad
\sum_{k\ge1}\frac{4^k}{R_{2^k}^2}=\frac{16}{R_0^2A^2D}\quad\text{if } B=1.
\]
In particular, $\sum_{k\ge1}4^k/L_{2^k}^2=4/5$, and for $V_n=\alpha^n+\beta^n$ with $(A,B)=(3,-1)$ we have $\sum_{k\ge0}4^k/V_{2^k}^2=1/5$.
\end{coro}

\medskip
When $D$ is a perfect square and $\alpha,\beta$ are multiplicatively dependent, $\alpha$ and $\beta$ are rational integers which are, up to sign, powers of a common integer. More precisely (see Section~\ref{sec:thm2}), there exist an integer $\gamma\ge2$ and integers $s>r\ge0$ with $\gcd(s,r)=1$ such that
\begin{equation}\label{eq:gamma}
|\alpha|=\gamma^s,\qquad|\beta|=\gamma^r .
\end{equation}
In this case we obtain results valid for \emph{all} powers $m$.

\medskip
\begin{theorem}\label{thm2}
Let $(R_n)_{n\ge0}$ be a non-degenerate binary recurrence sequence satisfying \eqref{eq1} whose discriminant $D$ is a perfect square. Assume that $\alpha$ and $\beta$ are multiplicatively dependent, and let $\gamma,s,r$ be as in \eqref{eq:gamma}. Let $(a_k)_{k\ge0}$ be a linear recurrence of algebraic numbers which is not identically zero, let $b$ be an algebraic number, and let $m\ge1$ and $d\ge2$ be integers. If
\[
\text{(i) } d\ge s+2,\qquad\text{or}\qquad\text{(ii) } m=2\ \text{and}\ s\le2,
\]
then the number $\Theta_m$ in \eqref{eq6} is transcendental.
\end{theorem}

\medskip
For instance, (ii) applies to $(\alpha,\beta)=(4,2)$, that is, to $R_n=g_14^n+g_22^n$, and to every sequence with $|\beta|=1$.

\medskip
The key ingredient in the proofs is the following complete description of the rational cases of \eqref{eq7} for $m=2$, which may be of independent interest.

\medskip
\begin{theorem}\label{thm1}
Let $a,b,c\in\C$ with $a\neq0$, let $d\ge2$ be an integer and let $f(z)$ be the function \eqref{eq7} with $m=2$. Then $f(z)$ is transcendental over $\C(z)$, except when $(d,a,b,c)=(2,4,0,1)$, in which case
\begin{equation}\label{eq:exceptional}
f(z)=\sum_{k\ge0}4^k\left(\frac{z^{2^k}}{1+z^{2^{k+1}}}\right)^2=\frac{z^2}{(1-z^2)^2}.
\end{equation}
\end{theorem}

\medskip
We now make a few comments on these results. To the best of our knowledge, Theorems~\ref{thm3}, \ref{thm2} and \ref{thm1} are the first transcendence results for lacunary reciprocal sums of powers $(R_{d^k}+b)^{m}$, $m\ge2$, for general binary recurrences, for coefficients $(a_k)$ given by arbitrary linear recurrences, and for arbitrary algebraic shifts $b$. They also determine exactly when such sums are algebraic. Compared with Theorem A, which deals with the Fibonacci and Lucas numbers with periodic coefficients and $b=0$, the presence of non-periodic coefficients such as $a_k=4^k$ leads to new algebraic values (see Corollary~\ref{cor:exc}).

For $m=1$ the exceptional algebraic cases of \eqref{eq:m1} are governed by Lucas-type telescoping identities. Theorem~\ref{thm1} shows that for squares there is exactly one more telescoping phenomenon, namely $G(z)-4G(z^2)=\bigl(z/(1+z^2)\bigr)^2$ with $G(z)=z^2/(1-z^2)^2$. With $z=e^{-x}$ this is the hyperbolic identity $\operatorname{cosech}^2x-4\operatorname{cosech}^22x=\operatorname{sech}^2x$. In particular, the transcendence of $\Theta_2$ cannot hold without restrictions.

For the proof of Theorem~\ref{thm1} we use a pole-counting argument (Lemma~\ref{lem:poles}) for rational solutions of $R(z)-aR(z^d)=h(z)$: $(d-1)$ times the number of poles of $R$ is at most the number of poles of $h$. This reduces the problem to six explicit configurations (Proposition~\ref{prop:list}). The same argument gives Theorem~\ref{thm2}(i) for every $m$, and it should be useful for other lacunary series.

Finally, Theorem~\ref{thm3} covers every recurrence with $|B|=1$, in particular the Fibonacci and Lucas numbers. For these sequences with $b=0$ and periodic $(a_k)$, the transcendence (indeed the algebraic independence) is contained in Theorem A.

\medskip
\begin{remark}\label{rem:geom}
If $g_1g_2=0$, then $R_n=g\rho^n$ is a geometric progression. If $|\rho|>1$, the proof of Theorem~\ref{thm3} together with Theorem~\ref{thm1} for $c=0$ (which is never exceptional) shows that $\Theta_2$ is transcendental. If $|\rho|=1$, then $\Theta_2$ may diverge or be algebraic; for example, $A=3$, $B=-2$, $R_0=R_1=1$ gives $R_n=1$, and then $\sum_k2^{-k}/R_{2^k}^2=2$.
\end{remark}

\medskip
The paper is organised as follows. In Section~\ref{sec:aux} we collect the preliminary results such as the results from Mahler's method that we need, the pole-counting lemma, and its consequences for rational solutions of Mahler equations. Theorem~\ref{thm1} is proved in Section~\ref{sec:thm1}, and Theorems~\ref{thm2} and \ref{thm3} and Corollary~\ref{cor:exc} are proved in Sections~\ref{sec:thm2} and \ref{sec:thm3}. We end with some open questions in Section~\ref{sec:open}.

\section{Preliminaries}\label{sec:aux}

We shall use the following two results of Ku.~Nishioka on Mahler functions. The first follows from the multiplicative independence of the $\omega_i$ and Masser's vanishing theorem \cite{masser1982}.

\medskip
\begin{lemma}[{\cite[Theorem 3.3.2]{nishiokaLNM}}]\label{lem1}
Let $K$ be an algebraic number field. For $1\le i\le q$ and $1\le j\le n(i)$ let $f_{ij}(z_1,\ldots,z_\ell)\in K[[z_1,\ldots,z_\ell]]$ be algebraically independent over $K(z_1,\ldots,z_\ell)$ and convergent in a polydisc $U$ around the origin. Let $d\ge2$ be an integer. Assume that for every $i$ the functions $f_{ij}$ $(1\le j\le n(i))$ satisfy
\begin{equation}\label{eq:sys}
f_{ij}(z_1,\ldots,z_\ell)=\sum_{p=1}^{j}a^{(i)}_{jp}f_{ip}(z_1^d,\ldots,z_\ell^d)+b_{ij}(z_1,\ldots,z_\ell)\qquad(1\le j\le n(i)),
\end{equation}
where $a^{(i)}_{jp}\in K$, $a^{(i)}_{11}=\cdots=a^{(i)}_{n(i)n(i)}=:a_i$, and $b_{ij}\in K(z_1,\ldots,z_\ell)$. Let $\omega=(\omega_1,\ldots,\omega_\ell)\in U\cap\Qbar^{\,\ell}$ be such that $\omega_1,\ldots,\omega_\ell$ are multiplicatively independent, $0<|\omega_1|,\ldots,|\omega_\ell|<1$, and every $b_{ij}$ is defined at $\omega^{d^k}=(\omega_1^{d^k},\ldots,\omega_\ell^{d^k})$ for all $k\ge0$. Then the numbers $f_{ij}(\omega)$ $(1\le i\le q,\ 1\le j\le n(i))$ are algebraically independent.
\end{lemma}

\medskip
\begin{lemma}[{\cite[Theorem 3.2.1]{nishiokaLNM}}]\label{lem2}
Let $f_{ij}(z_1,\ldots,z_\ell)\in\C[[z_1,\ldots,z_\ell]]$ $(1\le i\le q,\ 1\le j\le n(i))$ satisfy \eqref{eq:sys} with $a^{(i)}_{jp}\in\C$, $a_i\neq0$, $a^{(i)}_{j,j-1}\neq0$ $(2\le j\le n(i))$ and $b_{ij}\in\C(z_1,\ldots,z_\ell)$. Assume that $a_1,\ldots,a_q$ are distinct. If the functions $f_{ij}$ are algebraically dependent over $\C(z_1,\ldots,z_\ell)$, then $f_{i1}\in\C(z_1,\ldots,z_\ell)$ for some $i$.
\end{lemma}
% NOTE TO AUTHORS: please double-check the theorem numbers 3.3.2 and 3.2.1 against LNM 1631.

\medskip
In particular (take $q=n(1)=1$), a power series $f$ satisfying $f(z)=af(z^d)+b(z)$ with $a\neq0$ and $b\in\C(z)$ is either rational or transcendental over $\C(z)$.

\medskip
\begin{lemma}[{\cite[Theorem C.1]{st}}]\label{lem3}
Let $(a_n)_{n\ge0}$ be a sequence of algebraic numbers satisfying a recurrence
\[
a_n=A_1a_{n-1}+\cdots+A_ka_{n-k}\qquad(n\ge k)
\]
of minimal order $k\ge1$, with $A_1,\ldots,A_k\in\Qbar$ and $A_k\neq0$, and let
\[
x^k-A_1x^{k-1}-\cdots-A_k=\prod_{i=1}^{t}(x-\eta_i)^{m_i}
\]
with distinct $\eta_1,\ldots,\eta_t$. Then, for all $n\ge0$,
\[
a_n=P_1(n)\eta_1^n+\cdots+P_t(n)\eta_t^n,
\]
where $P_i$ is a non-zero polynomial of degree $m_i-1$ with coefficients in the field generated over $\Q$ by the $A_i$, the initial values $a_0,\ldots,a_{k-1}$ and the $\eta_i$. Moreover the $\eta_i$ are non-zero, and such a representation of a sequence is unique.
\end{lemma}

\medskip
\begin{lemma}\label{lem:feq}
Let $h(z_1,\ldots,z_\ell)$ be a rational function, regular at the origin with $h(0)=0$, let $\eta\neq0$, let $d\ge2$ and put
\[
F_j(z)=\sum_{k\ge0}k^j\eta^k\,h\bigl(z^{d^k}\bigr)\qquad(j\ge0),\qquad z^{d^k}:=(z_1^{d^k},\ldots,z_\ell^{d^k}).
\]
Then each $F_j$ converges in a neighbourhood of the origin, and
\[
F_j(z)=\eta\sum_{\ell'=0}^{j}\binom{j}{\ell'}F_{\ell'}(z^d)+\delta_{j0}\,h(z)\qquad(j\ge0).
\]
\end{lemma}

\medskip
\begin{proof}
Convergence follows from $|h(w)|\le C\max_i|w_i|$ near $0$. Shifting the index of summation and using $k^j=\sum_{\ell'}\binom{j}{\ell'}(k-1)^{\ell'}$ gives
\[
F_j(z)-\delta_{j0}h(z)=\sum_{k\ge1}k^j\eta^kh(z^{d^k})=\eta\sum_{k\ge0}(k+1)^j\eta^{k}h\bigl((z^d)^{d^{k}}\bigr)=\eta\sum_{\ell'=0}^{j}\binom{j}{\ell'}F_{\ell'}(z^d). \qedhere
\]
\end{proof}

\medskip
Thus $F_0,\ldots,F_J$ form a system of type \eqref{eq:sys}, with all diagonal coefficients equal to $\eta$ and subdiagonal coefficients $j\eta\neq0$.

\medskip
We now turn to rational solutions of Mahler equations. In the rest of this section $a\in\C^\times$, $d\ge2$, and $h\in\C(z)$ is regular at $0$ with $h(0)=0$. If $R\in\C(z)$ is regular at $0$ and satisfies
\begin{equation}\label{eq:mahler}
R(z)-aR(z^d)=h(z),
\end{equation}
we write $S$ for the set of poles of $R$ in $\C$, $T$ for the set of poles of $h$ in $\C$ (both are contained in $\C^\times$), and $\mu(\zeta)$, $\nu(\zeta)$ for the pole orders of $R$ and $h$ at $\zeta$ (zero if there is no pole).

\medskip
The series $F(z)=\sum_{k\ge0}a^kh(z^{d^k})$ is the unique power series with $F(0)=0$ satisfying \eqref{eq:mahler}: its coefficients are determined recursively by $F_n=h_n+aF_{n/d}$, where $F_{n/d}=0$ if $d\nmid n$. Hence \emph{$F$ is rational if and only if \eqref{eq:mahler} has a rational solution $R$ regular at $0$ with $R(0)=0$}, and then $F=R$.

\medskip
\begin{lemma}\label{lem:poles}
Let $R$ be as above. Then:
\begin{enumerate}[(a)]
\item For every $\zeta\in\C^\times$, $\mu(\zeta^d)\le\max(\mu(\zeta),\nu(\zeta))$, with equality if $\mu(\zeta)\neq\nu(\zeta)$. In particular, $\zeta\in S\setminus T$ implies $\mu(\zeta^d)=\mu(\zeta)$, and $\zeta\in T\setminus S$ implies $\mu(\zeta^d)=\nu(\zeta)$.
\item If $\rho\in S$ and $\zeta^d=\rho$, then $\zeta\in S\cup T$.
\item $(d-1)|S|\le|T|$.
\item If $T\neq\emptyset$ then $S\neq\emptyset$.
\item If $h(z)=z^j$ with $j\ge1$, then \eqref{eq:mahler} has no rational solution $R$ with $R(0)=0$.
\end{enumerate}
\end{lemma}

\begin{proof}
(a) Since $z\mapsto z^d$ is locally biholomorphic at $\zeta\neq0$, the pole order of $R(z^d)$ at $\zeta$ is $\mu(\zeta^d)$. Now use $aR(z^d)=R(z)-h(z)$ and $a\neq0$.
(b) By (a), $0<\mu(\rho)\le\max(\mu(\zeta),\nu(\zeta))$.
(c) The sets $\{\zeta:\zeta^d=\rho\}$, $\rho\in S$, are pairwise disjoint and have $d$ elements each. By (b) they lie in $S\cup T$, so $d|S|\le|S|+|T|$.
(d) If $S=\emptyset$ then $R(z)-aR(z^d)$ is a polynomial, whereas $h$ has a pole.
(e) Here $T=\emptyset$, so $S=\emptyset$ by (c), and $R$ is a non-zero polynomial with $R(0)=0$. Let $e=\operatorname{ord}_0R\ge1$ and $e'=\deg R\ge e$, where $\operatorname{ord}_0R$ denotes the order of vanishing of $R$ at $z=0$. The left-hand side of \eqref{eq:mahler} has order $e$ at $0$ and degree $de'$, so $e=j=de'\ge de>e$, a contradiction.
\end{proof}

\medskip
\begin{proposition}\label{prop:list}
Let $j\ge1$, let $D(z)=1+bz+cz^2\in\C[z]$ and $h(z)=z^j/D(z)^2$. Suppose that \eqref{eq:mahler} has a rational solution $R=P/Q$ with $P,Q\in\C[z]$ coprime, $Q(0)=1$ and $P(0)=0$. Then $d\in\{2,3\}$, and $(d,D,Q)$ is one of the following:
\begin{enumerate}[(A)]
\item $d=3$, $D=1+\varepsilon z+z^2$, $Q=(1-\varepsilon z)^2$, with $\varepsilon\in\{1,-1\}$;
\item $d=2$, $D=1+z^2$, $Q=(1-z^2)^2$;
\item $d=2$, $D=1-z+z^2$, $Q=(1+z+z^2)^2$;
\item $d=2$, $D=(1+z)^2$, $Q=(1-z)^4$;
\item $d=2$, $D=1-z^2$, $Q=(1-z)^2$;
\item $d=2$, $D=1+z$, $Q=(1-z)^2$.
\end{enumerate}
\end{proposition}

\begin{proof}
Here $T$ is the set of zeros of $D$, and $\nu(\tau)$ is twice the multiplicity of $\tau$ as a zero of $D$. If $D$ is constant then $h=z^j$, which is excluded by Lemma~\ref{lem:poles}(e). Hence $1\le|T|\le2$, and by Lemma~\ref{lem:poles}(c),(d) we have $S\neq\emptyset$ and $(d-1)|S|\le2$. In particular $d\le3$.

\medskip
\emph{Case $d=3$.} Then $|S|=1$, say $S=\{\rho\}$, and the three cube roots of $\rho$ lie in $S\cup T$, which has at most three elements. Hence $|T|=2$, $S\cap T=\emptyset$, and $S\cup T$ is the set of cube roots of $\rho$. Since $\rho\notin T$, Lemma~\ref{lem:poles}(a) gives $\rho^3\in S$, so $\rho^3=\rho$ and $\rho=\varepsilon\in\{\pm1\}$. Then $T=\{\varepsilon\omega,\varepsilon\omega^2\}$ with $\omega=e^{2\pi i/3}$, so $D=1+\varepsilon z+z^2$. For $\tau\in T$ we get $\mu(\varepsilon)=\mu(\tau^3)=\nu(\tau)=2$. Hence $Q=(1-\varepsilon z)^2$, which is (A).

\medskip
\emph{Case $d=2$, $|S|=2$.} Then $4=2|S|\le|S\cup T|\le4$, so $|T|=2$, $S\cap T=\emptyset$, and $S\cup T$ is the disjoint union of the pairs of square roots of the elements of $S$. Since $S\cap T=\emptyset$, squaring maps $S$ into $S$.

\medskip
If squaring is injective on $S$, it permutes $S$. The only fixed point in $\C^\times$ is $1$, so $S$ is a $2$-cycle $\{\rho,\rho^2\}$ with $\rho^4=\rho\neq\rho^2$, that is, $S=\{\omega,\omega^2\}$. The square roots of $\omega$ are $\pm\omega^2$ and those of $\omega^2$ are $\pm\omega$, so $T=\{-\omega,-\omega^2\}$ and $D=1-z+z^2$. By Lemma~\ref{lem:poles}(a), $\mu(\omega^2)=\nu(-\omega)=2$ and $\mu(\omega)=\nu(-\omega^2)=2$, so $Q=(1+z+z^2)^2$, this is (C).

\medskip
If squaring is not injective on $S$, then $S=\{\rho,-\rho\}$ with $\rho^2\in S$, so $\rho=\pm1$ and $S=\{1,-1\}$. Then $T=\{i,-i\}$, $D=1+z^2$, $\mu(-1)=\nu(i)=2$, and $\mu(1)=\mu((-1)^2)=\mu(-1)=2$ since $-1\notin T$. This gives $Q=(1-z^2)^2$, which is (B).

\medskip
\emph{Case $d=2$, $S=\{\rho\}$, $\rho\notin T$.} Then $\rho^2\in S$, so $\rho=1$, and $-1\in S\cup T$ forces $-1\in T$. If $D$ had a zero $\tau\neq-1$, then $\tau\notin S$, so $\mu(\tau^2)=\nu(\tau)>0$ and $\tau^2=1$, i.e.\ $\tau=1\in T$, which is impossible. Hence $D=(1+z)^e$ with $e\in\{1,2\}$ and $\mu(1)=\nu(-1)=2e$. This gives (D) for $e=2$ and (F) for $e=1$.

\medskip
\emph{Case $d=2$, $S=\{\rho\}$, $\rho\in T$.} Then $\pm\sqrt\rho\in S\cup T=T$, so $T=\{\sqrt\rho,-\sqrt\rho\}$, and $\rho\in T$ gives $\rho^2=\rho$, i.e.\ $\rho=1$. Thus $T=\{1,-1\}$ and $D=1-z^2$. Since $-1\notin S$, we get $\mu(1)=\nu(-1)=2$, so $Q=(1-z)^2$, which is (E).
\end{proof}

\medskip
\begin{remark}\label{rem:clear}
In the cases (A), (B), (C), (D), (F) one checks that $Q(z^d)=Q(z)D(z)^2$. Multiplying \eqref{eq:mahler} by $Q(z^d)$ therefore gives the polynomial identity
\begin{equation}\label{eq:clear}
aP(z^d)=P(z)D(z)^2-z^jQ(z).
\end{equation}
In case (E), $Q(z^2)=D(z)^2=(1-z^2)^2$, and multiplying by $D(z)^2$ gives $aP(z^2)=P(z)(1+z)^2-z^j$. Moreover, if $\deg h\le0$ then $\deg P\le\deg Q$: otherwise $R(z)-aR(z^d)$ would grow like a positive power of $z$ at $\infty$.
\end{remark}

\section{Proof of Theorem \ref{thm1}}\label{sec:thm1}

We first prove Theorem~\ref{thm1}, since the other results depend on it. At the end of this section we deduce two consequences for Mahler functions (Lemmas~\ref{lem4} and \ref{lem:F1}), which will be used in Sections~\ref{sec:thm2} and \ref{sec:thm3}.

\medskip
\emph{Proof of Theorem~\ref{thm1}.} The function $f$ satisfies
\begin{equation}\label{eq20}
f(z)=af(z^d)+\left(\frac{z}{1+bz+cz^2}\right)^2 .
\end{equation}
By Lemma~\ref{lem2} (with $q=n(1)=1$), $f$ is transcendental over $\C(z)$ unless $f\in\C(z)$. Suppose that $f=P/Q$ is rational, with $P,Q$ coprime, $Q(0)=1$ and $P(0)=0$. Then $R=f$ satisfies \eqref{eq:mahler} with $h=z^2/D^2$ and $D=1+bz+cz^2$. By Proposition~\ref{prop:list} (with $j=2$), $(d,D,Q)$ is one of (A)--(F). In each case $\deg h\le0$, so $\deg P\le\deg Q$ by Remark~\ref{rem:clear}.

\medskip
We first observe that $P(z)=z^2+O(z^3)$. Indeed, let $e=\operatorname{ord}_0P\ge1$. In \eqref{eq:clear}, and in the analogous identity for (E), the left-hand side has order $de>e$. If $e\neq2$, the right-hand side has order $\min(e,2)<de$, which is impossible. So $e=2$, and comparing the coefficients of $z^2$ gives $P(z)=z^2+\cdots$.

\medskip
\emph{(A)}: $\deg Q=2$, so $P=z^2$. Then \eqref{eq:clear} reads
\[
az^6=z^2\bigl(D^2-Q\bigr)=z^3(2\varepsilon+z)(2+z^2),
\]
whose right-hand side has non-zero coefficient $4\varepsilon$ at $z^3$. This is a contradiction.

\medskip
\emph{(E)}: $P=z^2$, and $az^4=z^2(1+z)^2-z^2=2z^3+z^4$. This is a contradiction.

\medskip
\emph{(F)}: $P=z^2$, and $az^4=z^2\bigl((1+z)^2-(1-z)^2\bigr)=4z^3$. This is a contradiction.

\medskip
In the cases (B), (C), (D) we have $d=2$ and $\deg Q=4$, so $P=z^2+p_3z^3+p_4z^4$. The left-hand side $aP(z^2)$ of \eqref{eq:clear} contains only even powers of $z$, so the odd coefficients of $P(z)D(z)^2-z^2Q(z)$ must vanish.

\medskip
\emph{(C)}: the coefficients of $z^3,z^7,z^5$ on the right are $p_3-4$, $p_3-2p_4$ and $3p_3-2p_4-4$. The first two give $p_3=4$ and $p_4=2$, and then the third equals $4\neq0$. This is a contradiction.

\medskip
\emph{(D)}: the coefficients of $z^3,z^7,z^5$ are $p_3+8$, $p_3+4p_4$ and $6p_3+4p_4+8$. The first two give $p_3=-8$ and $p_4=2$, and then the third equals $-32\neq0$. This is a contradiction.

\medskip
\emph{(B)}: the coefficient of $z^3$ is $p_3$, so $p_3=0$. Comparing the coefficients of $z^6$ gives $2p_4=ap_3=0$, and comparing the coefficients of $z^4$ gives $a=p_4+4=4$. So necessarily $a=4$, $b=0$, $c=1$, $d=2$ and $P=z^2$. Conversely, $G(z)=z^2/(1-z^2)^2$ does satisfy
\[
G(z)-4G(z^2)=\frac{z^2(1+z^2)^2-4z^4}{(1-z^4)^2}=\frac{z^2(1-z^2)^2}{(1-z^4)^2}=\left(\frac{z}{1+z^2}\right)^2,
\]
and $G(0)=0$, so $f=G$ in this case. This proves Theorem~\ref{thm1}. \qed

\medskip
\begin{lemma}\label{lem4}
Let $\eta,b,c\in\C$ with $\eta\neq0$, let $d\ge2$, and put
\[
F(z_1,z_2)=\sum_{k\ge0}\eta^k\left(\frac{z_1^{d^k}}{1+bz_1^{d^k}+cz_2^{d^k}}\right)^2 .
\]
Then $F$ is transcendental over $\C(z_1,z_2)$.
\end{lemma}

\begin{proof}
By Lemma~\ref{lem:feq} and Lemma~\ref{lem2} it suffices to show that $F\notin\C(z_1,z_2)$. Suppose $F=A/B$ with $A,B\in\C[z_1,z_2]$ coprime. If $B(z_1,0)\equiv0$, then $z_2\mid B$, and $A=FB$ gives $A(z_1,0)\equiv0$, so $z_2\mid A$, a contradiction. Hence $F(z,0)=A(z,0)/B(z,0)\in\C(z)$. But $F(z,0)=\sum_k\eta^k\bigl(z^{d^k}/(1+bz^{d^k})\bigr)^2$ is the function \eqref{eq7} with $c=0$, which is transcendental by Theorem~\ref{thm1}. This is a contradiction.
\end{proof}

\begin{lemma}\label{lem:F1}
Let $h(z)=\bigl(z/(1+z^2)\bigr)^2$. Then $F_1(z)=\sum_{k\ge0}k\,4^kh(z^{2^k})\notin\C(z)$.
\end{lemma}

\begin{proof}
By Lemma~\ref{lem:feq} and Theorem~\ref{thm1},
\[
F_1(z)-4F_1(z^2)=4F_0(z^2)=\frac{4z^4}{(1-z^4)^2}=\frac{1}{4(1-z)^2}\bigl (1+O(1-z)\bigr)\qquad(\text{as }z\to1).
\]
Suppose $F_1$ is rational, and let $p\ge0$ be its pole order at $z=1$, so that $F_1(z)=C(1-z)^{-p}(1+O(1-z))$ with $C\neq0$ (or $F_1$ is regular at $1$). Since $1-z^2=(1-z)(1+z)$, we have $F_1(z^2)=C2^{-p}(1-z)^{-p}(1+O(1-z))$. Hence
\[
F_1(z)-4F_1(z^2)=C\bigl(1-2^{2-p}\bigr)(1-z)^{-p}+O\bigl((1-z)^{-p+1}\bigr).
\]
If $p\neq2$, the pole order of the left-hand side at $1$ is $p$ (if $p>0$) or $0$, which is never $2$. If $p=2$, the left-hand side is $O((1-z)^{-1})$. Either way this contradicts the right-hand side, which has a pole of order exactly $2$ at $1$.
\end{proof}

\section{Proof of Theorem \ref{thm2}}\label{sec:thm2}

Since $D$ is a perfect square and $A^2\equiv D\pmod 2$, the roots $\alpha=(A+\sqrt D)/2$ and $\beta=(A-\sqrt D)/2$ are rational integers. By non-degeneracy $|\alpha|>|\beta|\ge1$. Since $\alpha,\beta$ are multiplicatively dependent, $|\alpha|^x=|\beta|^y$ for some integers $(x,y)\neq(0,0)$.

\medskip
If $|\beta|=1$, put $\gamma=|\alpha|$, $s=1$ and $r=0$. Otherwise both $|\alpha|,|\beta|\ge2$ are multiplicatively dependent positive integers. By unique factorisation they are powers of a common integer $\gamma_0\ge2$ that is not a perfect power: $|\alpha|=\gamma_0^{s_0}$ and $|\beta|=\gamma_0^{r_0}$. With $g=\gcd(s_0,r_0)$, put $\gamma=\gamma_0^g$, $s=s_0/g$ and $r=r_0/g$. In both cases \eqref{eq:gamma} holds, with $s>r\ge0$ and $\gcd(s,r)=1$.

\medskip
Write $\alpha=\varepsilon_1\gamma^s$, $\beta=\varepsilon_2\gamma^r$ with $\varepsilon_1,\varepsilon_2\in\{\pm1\}$. For $k\ge1$ the signs $\varepsilon_i^{d^k}=\varepsilon_i^d$ do not depend on $k$. Put $N=d^k$ and $w=\gamma^{-N}$. Then
\[
R_N+b=g_1\varepsilon_1^d\gamma^{sN}\Bigl(1+u_1w^{s}+u_2w^{s-r}\Bigr),
\]
where
\[
u_1=\frac{b\,\varepsilon_1^d}{g_1},\qquad u_2=\frac{g_2(\varepsilon_1\varepsilon_2)^d}{g_1}\neq0 .
\]
Put $E(z)=1+u_1z^s+u_2z^{s-r}$ and $h(z)=\bigl(z^s/E(z)\bigr)^m$. Then $(R_N+b)^{-m}=(g_1\varepsilon_1^d)^{-m}h(\gamma^{-N})$. Choose $k_0\ge1$ so large that $\omega:=\gamma^{-d^{k_0}}$ satisfies $E(\omega^{d^k})\neq0$ for all $k\ge0$ and that all the power series below converge at $\omega$. This is possible because $\omega^{d^k}\to0$ rapidly and $E(0)=1$. In particular $R_{d^k}+b\neq0$ for $k\ge k_0$. By Lemma~\ref{lem3}, $a_{k+k_0}=\sum_{i=1}^t\sum_{j=0}^{m(i)}\mu_{ij}k^j\eta_i^k$, with distinct non-zero algebraic $\eta_i$, algebraic $\mu_{ij}$ not all zero, and $m(i)=m_i-1$. Hence
\[
\theta^*:=\sum_{k\ge k_0}\frac{a_k}{(R_{d^k}+b)^m}=(g_1\varepsilon_1^d)^{-m}\sum_{i=1}^{t}\sum_{j=0}^{m(i)}\mu_{ij}\,f_{ij}(\omega),\qquad f_{ij}(z)=\sum_{k\ge0}k^j\eta_i^k\,h\bigl(z^{d^k}\bigr),
\]
and the number \eqref{eq6} differs from $\theta^*$ by a finite sum of algebraic numbers.

\medskip
 By Lemma~\ref{lem:feq}, for each $i$ the functions $f_{i0},\ldots,f_{im(i)}$ satisfy a system \eqref{eq:sys} with diagonal coefficients $\eta_i$, non-zero subdiagonal coefficients, and rational inhomogeneous terms. The $\eta_i$ are distinct and non-zero. By Lemma~\ref{lem2}, all $f_{ij}$ are algebraically independent over $\C(z)$, hence over $K(z)$, where $K$ is a number field containing all the coefficients. By Lemma~\ref{lem1} with $\ell=1$, the numbers $f_{ij}(\omega)$ are algebraically independent. In particular $1$ and the $f_{ij}(\omega)$ are linearly independent over $\Qbar$. Since the $\mu_{ij}$ are not all zero, $\theta^*$ is transcendental, and so is \eqref{eq6}.

\medskip
 Fix $i$ and suppose that $R=f_{i0}$ is rational. Then $R(0)=0$ and $R(z)-\eta_iR(z^d)=h(z)$. If $r=0$, then $s=1$ and $E(z)=1+(u_1+u_2)z$. If moreover $u_1+u_2=0$, then $h=z^m$, which is impossible by Lemma~\ref{lem:poles}(e). In all other cases $E$ is non-constant (recall $u_2\neq0$ and $s-r\ge1$), so the set $T$ of poles of $h$ (the zeros of $E$) is non-empty and has $|T|\le\deg E\le s$.

\medskip
(i) If $d\ge s+2$, Lemma~\ref{lem:poles}(c) gives $(d-1)|S|\le s<d-1$, so $S=\emptyset$. This contradicts Lemma~\ref{lem:poles}(d).

\medskip
(ii) Let $m=2$ and $s\le2$. If $s=1$, then $h=z^2/(1+vz)^2$ with $v=u_1+u_2\neq0$. This is \eqref{eq20} with $c=0$, which is never rational by Theorem~\ref{thm1}.

\medskip
If $s=2$, then $r=1$, $E(z)=1+u_2z+u_1z^2$ and $h=z^4/E^2$. By Proposition~\ref{prop:list} with $j=4$, $(d,E,Q)$ is one of (A)--(F). Since the coefficient $u_2$ of $z$ in $E$ is non-zero, cases (B) and (E) are excluded, so we are in case (A), (C), (D) or (F), and \eqref{eq:clear} holds with $j=4$. In cases (A), (C), (D) we have $\deg h=0$, so $\deg P\le\deg Q$. In case (F) we have $\deg h=2$, so $\deg P\le\deg Q+1=3$, since $\deg R=e>0$ would force $de=2$.

\medskip
Let $e=\operatorname{ord}_0P$. If $P=0$, \eqref{eq:clear} gives $z^4Q=0$, which is absurd. Comparing orders at $0$ in \eqref{eq:clear}: the left-hand side has order $de>e$, while the right-hand side has order $\min(e,4)$ if $e\neq4$. Hence $e=4$. This is impossible in cases (A) and (F), where $\deg P\le3$.

\medskip
In cases (C) and (D), $\deg P\le4$ forces $P=pz^4$, and \eqref{eq:clear} becomes $apz^4=pD^2-Q$. The constant term gives $p=1$. Then $az^4=D^2-Q$, which equals $-4z(1+z^2)$ in case (C) and $8z(1+z^2)$ in case (D). This is a contradiction.

\medskip
Hence $f_{i0}\notin\C(z)$ for every $i$, and Theorem~\ref{thm2} follows. \qed

\medskip
\section{Proof of Theorem \ref{thm3} and Corollary \ref{cor:exc}}\label{sec:thm3}

\emph{Proof of Theorem~\ref{thm3}.} Recall from Section~\ref{sec:intro} that $A\neq0$, $|\alpha|>|\beta|>0$ and $|\alpha|>1$. As in the proof of Theorem~\ref{thm2}, by Lemma~\ref{lem3} we write $a_{k+k_0}=\sum_{i,j}\mu_{ij}k^j\eta_i^k$, with $\mu_{ij}$ not all zero. Here $k_0\ge1$ is chosen large enough, and the number \eqref{eq9} differs from
\[
\theta^*=\sum_{k\ge k_0}\frac{a_k}{(R_{d^k}+b)^2}
\]
by an algebraic number. We distinguish two cases.

\medskip
\emph{Case I: $\alpha,\beta$ multiplicatively independent.} For $N=d^k$,
\[
R_N+b=g_1\alpha^N\Bigl(1+\frac{b}{g_1}\alpha^{-N}+\frac{g_2}{g_1}\Bigl(\frac{\beta}{\alpha}\Bigr)^N\Bigr).
\]
Put
\[
f_{ij}(z_1,z_2)=\sum_{k\ge0}k^j\eta_i^k\left(\frac{z_1^{d^k}}{1+bg_1^{-1}z_1^{d^k}+g_2g_1^{-1}z_2^{d^k}}\right)^2,\qquad
\omega=\bigl(\alpha^{-d^{k_0}},\,(\beta/\alpha)^{d^{k_0}}\bigr).
\]
Then $\theta^*=g_1^{-2}\sum_{i,j}\mu_{ij}f_{ij}(\omega)$. By Lemma~\ref{lem4}, $f_{i0}\notin\C(z_1,z_2)$ for each $i$. By Lemma~\ref{lem:feq} and Lemma~\ref{lem2}, the $f_{ij}$ are algebraically independent over $\C(z_1,z_2)$. The coordinates $\omega_1=\alpha^{-d^{k_0}}$ and $\omega_2=(\beta/\alpha)^{d^{k_0}}$ are multiplicatively independent because $\alpha$ and $\beta$ are, and $0<|\omega_1|,|\omega_2|<1$. Choosing $k_0$ large makes $\omega$ lie in the polydisc of convergence and avoid the poles of the inhomogeneous terms at all $\omega^{d^k}$. Lemma~\ref{lem1} then shows that the $f_{ij}(\omega)$ are algebraically independent, so $\theta^*$ is transcendental.

\medskip
\emph{Case II: $D$ is not a perfect square and $\alpha,\beta$ are multiplicatively dependent.} Let $\alpha^x\beta^y=1$ with $(x,y)\neq(0,0)$. Applying the non-trivial automorphism of $\Q(\sqrt D)$ gives $\alpha^y\beta^x=1$. Hence $(\alpha\beta)^{x+y}=1$ and $(\alpha/\beta)^{x-y}=1$. Since $\alpha/\beta$ is not a root of unity, $x=y\neq0$, so $(\alpha\beta)^{2x}=1$ and $|B|=1$. Conversely, if $|B|=1$ then $\alpha\beta=\pm1$ and $\alpha,\beta$ are dependent. Also $g_1g_2\neq0$ automatically, since $g_1=0$ would give $R_1=R_0\beta$ with $\beta\notin\Q$, i.e.\ $R_0=R_1=0$.

\medskip
Since $\beta=-B\alpha^{-1}$, for $N=d^k$ with $k\ge1$,
\[
R_N+b=g_1\alpha^N\bigl(1+b'\alpha^{-N}+c'\alpha^{-2N}\bigr),\qquad b'=\frac{b}{g_1},\quad c'=\frac{(-B)^dg_2}{g_1}\neq0 .
\]
Here we used $(-B)^{d^k}=(-B)^d$ for $k\ge1$. Put $h(z)=\bigl(z/(1+b'z+c'z^2)\bigr)^2$, $f_{ij}(z)=\sum_kk^j\eta_i^kh(z^{d^k})$ and $\omega=\alpha^{-d^{k_0}}$. Then $\theta^*=g_1^{-2}\sum_{i,j}\mu_{ij}f_{ij}(\omega)$.

\medskip
If $(d,b',c')\neq(2,0,1)$, or if no $\eta_i$ equals $4$, then by Theorem~\ref{thm1} $f_{i0}\notin\C(z)$ for all $i$. As in Step 3 of Section~\ref{sec:thm2} (Lemmas~\ref{lem2} and \ref{lem1} with $\ell=1$), $\theta^*$ is transcendental.

\medskip
Now let $(d,b',c')=(2,0,1)$, i.e.\ $d=2$, $b=0$ and $g_2=g_1$ (because $(-B)^2=1$), which is equivalent to $2R_1=AR_0$. Suppose also that $\eta_{i^*}=4$ for some $i^*$. Then $f_{i^*0}=G=z^2/(1-z^2)^2$ is rational by Theorem~\ref{thm1}, and $f_{i0}\notin\C(z)$ for $i\neq i^*$. If $m(i^*)\ge1$, the functions $f_{i^*1},\ldots,f_{i^*m(i^*)}$ satisfy, by Lemma~\ref{lem:feq},
\[
f_{i^*j}(z)=4\sum_{\ell'=1}^{j}\binom{j}{\ell'}f_{i^*\ell'}(z^2)+4G(z^2),
\]
which is a system of type \eqref{eq:sys} with rational inhomogeneous term $4G(z^2)$. Its first function $f_{i^*1}$ is not rational by Lemma~\ref{lem:F1}. Applying Lemma~\ref{lem2} to the systems $\{f_{ij}\}_{0\le j\le m(i)}$ for $i\neq i^*$ together with $\{f_{i^*j}\}_{1\le j\le m(i^*)}$, all these functions are algebraically independent over $\C(z)$. By Lemma~\ref{lem1} their values at $\omega$ are algebraically independent; note that $G(z^2)$ is defined at every $\omega^{2^k}$. Since $G(\omega)\in\Qbar$, we get
\[
\theta^*\in\Qbar\iff\mu_{ij}=0\ \text{for all }(i,j)\neq(i^*,0)\iff a_{k+k_0}=\mu_{i^*0}4^k\ \ (k\ge0).
\]
By the uniqueness in Lemma~\ref{lem3}, the last condition is equivalent to $a_k=\lambda4^k$ for all $k\ge0$, with $\lambda=4^{-k_0}\mu_{i^*0}\neq0$. This proves that the number \eqref{eq9} is transcendental unless \eqref{eq:E} holds, and that it is algebraic when \eqref{eq:E} holds. This completes the proof of Theorem~\ref{thm3}. \qed

\begin{proof}[Proof of Corollary \ref{cor:exc}]
Here $g_1=g_2=R_0/2$. If $B=-1$ then $\beta=\alpha^{-1}$, and if $B=1$ then $\beta=-\alpha^{-1}$. In either case, for $k\ge0$ (if $B=-1$) or $k\ge1$ (if $B=1$),
\[
\frac{1}{R_{2^k}^2}=g_1^{-2}\,h\bigl(\alpha^{-2^k}\bigr),\qquad h(z)=\Bigl(\frac{z}{1+z^2}\Bigr)^2 .
\]
Since $G(z)-4G(z^2)=h(z)$ and $4^KG(z^{2^K})\to0$ for $|z|<1$, telescoping gives
\[
\sum_{k\ge k_1}4^kh\bigl(z^{2^k}\bigr)=4^{k_1}G\bigl(z^{2^{k_1}}\bigr)\qquad(|z|<1).
\]

For $B=-1$ and $k_1=0$, we obtain $g_1^{-2}G(\alpha^{-1})=g_1^{-2}(\alpha-\alpha^{-1})^{-2}=g_1^{-2}(\alpha-\beta)^{-2}=4/(R_0^2D)$ and for $B=1$ and $k_1=1$, we obtain $4g_1^{-2}G(\alpha^{-2})=4g_1^{-2}(\alpha^2-\alpha^{-2})^{-2}=4g_1^{-2}\bigl((\alpha-\beta)(\alpha+\beta)\bigr)^{-2}=16/(R_0^2A^2D)$.

\medskip
Also for the Lucas numbers, $R_0=2$, $A=1$ and $D=5$. For $(A,B)=(3,-1)$ and $V_n$, $R_0=2$ and $D=5$.
\end{proof}

\section{Concluding remarks}\label{sec:open}

We end with some remarks and questions which arise naturally from the present work.

\medskip
(1) When $D$ is a perfect square, $\alpha,\beta$ are multiplicatively dependent, $s\ge3$ and $d\le s+1$, Theorem~\ref{thm2} does not decide the nature of $\Theta_2$. Then we need to know whether the function $\sum_k\eta^k\bigl(z^{sd^k}/(1+u_1z^{sd^k}+u_2z^{(s-r)d^k})\bigr)^2$ can be rational (see Section~\ref{sec:thm2}). The same question for $m\ge3$ and $d\le s+1$ is also open.

\medskip
(2) It would be interesting to determine all the rational functions of the form \eqref{eq7} for $m\ge3$. This would give the analogue of Theorem~\ref{thm3} for all powers $m$.

\medskip
(3) The method applies to sums $\sum_ka_k/(R_{hd^k+\ell}+b)^2$ with $h\ge1$ and $\ell\in\Z$. The exceptional cases then have to be determined separately.

\backmatter

\section*{Declarations}

\begin{itemize}
\item Funding: % TODO (authors): insert funding information, or write "Not applicable".
Not applicable.
\item Competing interests: The authors have no competing interests to declare that are relevant to the content of this article.
\item Data availability: Data sharing is not applicable to this article as no datasets were generated or analysed during the current study.
\item Author contributions: All authors contributed equally to this work. % TODO (authors): adjust if needed.
\end{itemize}
\bibliography{references}

\end{document}